\documentclass{amsart}
\pdfoutput=1 

\usepackage[all,hyperref]{bi-discrete} 
\usepackage{mathtools,amssymb,enumitem}
\usepackage{hyperref}
\usepackage[backend=biber,maxbibnames=5,maxalphanames=5,style=alphabetic,bibencoding=utf8,giveninits,url=false,isbn=false]{biblatex}
\AtBeginBibliography{\small}
\SetSymbolFont{stmry}{bold}{U}{stmry}{m}{n}

\usepackage{tikz}
\usetikzlibrary{calc}
\usetikzlibrary{arrows.meta}

\definecolor{kuhnred}{RGB}{182,59,47}
\definecolor{kuhnblue}{RGB}{34,89,178}
\definecolor{kuhngreen}{RGB}{24,116,72}

\usepackage[ruled,vlined,norelsize,noend]{algorithm2e}

\newcommand{\Bisec}{{\ensuremath{\mathrm{BisecMT}}}}
\newcommand{\bisec}{\Bisec}
\newcommand{\BisecT}{\Bisec(\mathcal{T}_0)}

\newcommand{\Omegabar}{\overline{\Omega}}

\newcommand{\tria}{\ensuremath{\mathcal{T}}}
\newcommand{\edges}{\ensuremath{\mathcal{E}}}
\newcommand{\pop}{\mathcal{P}}
\newcommand{\gen}{{\tt gen}}

\newcommand{\level}{{\tt lvl}}

\newcommand{\type}{{\tt type}}
\newcommand{\genSharp}{{\tt gen^\sharp}}

\newcommand{\dist}{{\distance}}
\newcommand{\Len}{{\operatorname{Len}}}

\newcommand{\refine}{{\tt refine}}

\newcommand{\mtree}{\ensuremath{\mathbb{T}}}

\providecommand{\simplex}[1]{\llbracket{#1}\rrbracket}

\newcommand{\bse}{{\tt bse}}
\newcommand{\bsv}{{\tt bsv}}

\newcommand{\children}{{\tt children}}

\newcommand{\parentof}{\mathrel{\lessdot}}

\newcommand{\cP}{{\mathcal{P}}}
\newcommand{\cU}{{\mathcal{U}}}

\usepackage{xcolor}

\begin{document}

\author{Lars Diening}
\author{Johannes Storn}
\address[L.\ Diening]{Department of Mathematics, Bielefeld University, Postfach 10 01 31, 33501 Bielefeld, Germany}
\email{lars.diening@uni-bielefeld.de}
\address[J.\ Storn]{Faculty of Mathematics \& Computer Science, Institute of Mathematics, Leipzig University, Augustusplatz 10, 04109 Leipzig, Germany}
\email{johannes.storn@uni-leipzig.de}
\thanks{This work was funded by the Deutsche Forschungsgemeinschaft (DFG, German Research Foundation) – SFB 1283/2 2021 – 317210226.}

\begin{abstract}
We prove closure estimates for the Maubach--Traxler bisection in any dimension. In contrast to previous works, the closure estimate involves constants that depend on the dimension, the maximal number of colors in the initialization, and the maximum initial vertex valence, but \textit{not} on shape regularity or quasi-uniformity.
\end{abstract}

\title[Geometry-independent closure estimates]{Geometry-independent closure estimates for Maubach--Traxler bisections}

\maketitle


\section{Introduction}\label{sec:introduction}
A central difficulty in the analysis of adaptive finite element methods is that local mesh sizes may vary across many scales, which often precludes standard arguments that combine inverse estimates with global approximation properties. A common way to handle this heterogeneity is to exploit the refinement history: one relates the local mesh size of an element to the number of bisections required to produce it from an ancestor in the initial triangulation. When the initial triangulation is quasi-uniform -- so that all initial simplices have comparable size -- this relation between this number and the mesh size can be leveraged to control distances between elements and to compare their sizes.
In practical applications, however, the mesh must frequently resolve geometric features on vastly different length scales. The initial triangulation is then typically highly graded and far from uniform. In such situations, constants in key estimates -- such as closure estimates \cite{BinevDahmenDeVore2004,Stevenson08,DieningGehringStorn23}, grading results \cite{GaspozHeineSiebert2016,DieningStornTscherpel23}, or optimal preconditioners \cite{AksoyluBondHolst03,WuChen06,WuZheng17} -- can become prohibitively large.
To remove this geometric dependence from closure estimates, we introduce an intrinsic notion of distance on triangulations. Our construction maps each initial simplex affinely onto a face of a reference simplex and measures local distances in this embedded representation; a global distance is then obtained via the induced length structure.
 This leads to a notion of distance that is independent of both shape-regularity and the initial element sizes. The resulting distance depends only on the neighbor relations of the triangulation and the number of colors used in the initialization, cf.~Definition~\ref{def:gcoloring} below, and is therefore robust under deformations and strong grading. We apply this notion of distance to derive closure estimates that are independent of shape-regularity and quasi-uniformity of the initial mesh; the bound depends only on the maximal number of elements in initial patches and on the maximal number of colors in the initial coloring.

The paper is structured as follows. Section~\ref{sec:bisecmt} introduces the bisection routine of \cite{Maubach95} and the (extended) concept of generations from \cite{DieningStornTscherpel23} needed throughout this paper. Section~\ref{sec:EmbeddIndepDist} then introduces the intrinsic length structure. We exploit this structure in Section~\ref{sec:Closure} to derive the closure estimate.

\subsubsection*{Existing literature}
The closure estimate controls the total number of newly created elements by the accumulated number of marked elements and is a key ingredient in the optimality analysis of adaptive finite element methods, cf.~\cite{CarstensenFeischlPagePraetorius2014}. Binev, Dahmen, and DeVore~\cite{BinevDahmenDeVore2004} established this estimate for newest vertex bisection in two dimensions. Stevenson~\cite{Stevenson08} extended it to arbitrary dimensions under a matching condition on the initial triangulation. In two dimensions, Karkulik, Pavlicek, and Praetorius~\cite{KarkulikPavlicekPraetorius2013} removed the compatibility assumptions on the initial labeling. For arbitrary dimensions, Diening, Gehring, and Storn~\cite{DieningGehringStorn23} introduced an initialization based on vertex coloring that ensures the closure estimate for any conforming initial triangulation without preliminary refinement.

The applicability to arbitrary initial triangulations does not, however, remove the geometric dependence of the closure constant. In particular, the bound in~\cite{DieningGehringStorn23} still involves the shape-regularity and quasi-uniformity of the initial mesh. Holst, Licht, and Lyu~\cite{HolstLichtLyu} established a purely combinatorial closure estimate for newest vertex bisection on general triangular meshes. Their constant depends only on the maximal number of triangles in initial vertex patches and is independent of the geometry. 
The present work derives such geometry-independent bounds in arbitrary dimensions using an alternative approach.
\section{Bisection routine of Maubach and Traxler}\label{sec:bisecmt}
In this section we describe the bisection routine of Maubach \cite{Maubach95}. An equivalent algorithm has independently been suggested by Traxler \cite{Traxler1997}. For the special case $d=2$ the routine is also known as newest vertex bisection and goes back to Mitchell \cite{Mitchell1991}, whereas in $d=3$ dimensions an equivalent routine has been suggested by Kossaczk\'{y}~\cite{Kossaczky94}. Besides the algorithm, we introduce mesh quantities needed throughout this paper
\subsection{Bisection of the Kuhn cube}\label{subsec:BisecKuhn}
\begin{figure}[ht!]
  \begin{tikzpicture}[scale=3]
    \draw (0,0) -- (1,0) -- (1,1) -- cycle; \draw (0,0) -- (0,1) -- (1,1) -- cycle; \draw[dashed] (.5,.5) -- (0,1); \draw[dashed] (.5,.5) -- (0,.5); \draw[dashed] (.5,.5) -- (1,0); \draw[dashed] (.5,.5) -- (.5,0); \draw[dashed] (.5,.5) -- (.5,1); \draw[dashed] (.5,.5) -- (1,.5);
  \end{tikzpicture}
  \hspace*{.5cm}
  \begin{tikzpicture}[%
    x={(0:1cm)}, y={(30:0.5cm)}, z={(90:1.0cm)}, scale=12/5]
    \draw (0,0,0) -- (1,0,0) -- (1,0,1) -- cycle; \draw (0,0,0) -- (0,0,1) -- (1,0,1) -- cycle; \draw (1,0,0) -- (1,1,0) -- (1,1,1) -- cycle; \draw (1,0,0) -- (1,0,1) -- (1,1,1) -- cycle; \draw (0,0,1) -- (1,0,1) -- (1,1,1) -- cycle; \draw (0,0,1) -- (0,1,1) -- (1,1,1) -- cycle; \draw[dashed] (1/2,0,1/2) -- (0,0,1); \draw[dashed] (1/2,0,1/2) -- (1,0,0); \draw[dashed] (1,1/2,1/2) -- (1,0,1); \draw[dashed] (1,1/2,1/2) -- (1,1,0); \draw[dashed] (1/2,1/2,1) -- (1,0,1); \draw[dashed] (1/2,1/2,1) -- (0,1,1); \draw[dashed] (1/2,0,1/2) -- (0,0,1/2); \draw[dashed] (1/2,0,1/2) -- (1,0,1/2); \draw[dashed] (1/2,0,1/2) -- (1/2,0,0); \draw[dashed] (1/2,0,1/2) -- (1/2,0,1); \draw[dashed] (1,1/2,1/2) -- (1,0,1/2); \draw[dashed] (1,1/2,1/2) -- (1,1,1/2); \draw[dashed] (1,1/2,1/2) -- (1,1/2,0); \draw[dashed] (1,1/2,1/2) -- (1,1/2,1); \draw[dashed] (1/2,1/2,1) -- (0,1/2,1); \draw[dashed] (1/2,1/2,1) -- (1,1/2,1); \draw[dashed] (1/2,1/2,1) -- (1/2,0,1); \draw[dashed] (1/2,1/2,1) -- (1/2,1,1);
  \end{tikzpicture}
  \caption{Partition of Kuhn cube~$[0,1]^d$ for $d=2,3$ (solid lines) and after $d$ uniform refinements (dashed lines), which corresponds to the Tucker--Whitney partition}\label{fig:TuckerWhitner}
\end{figure}
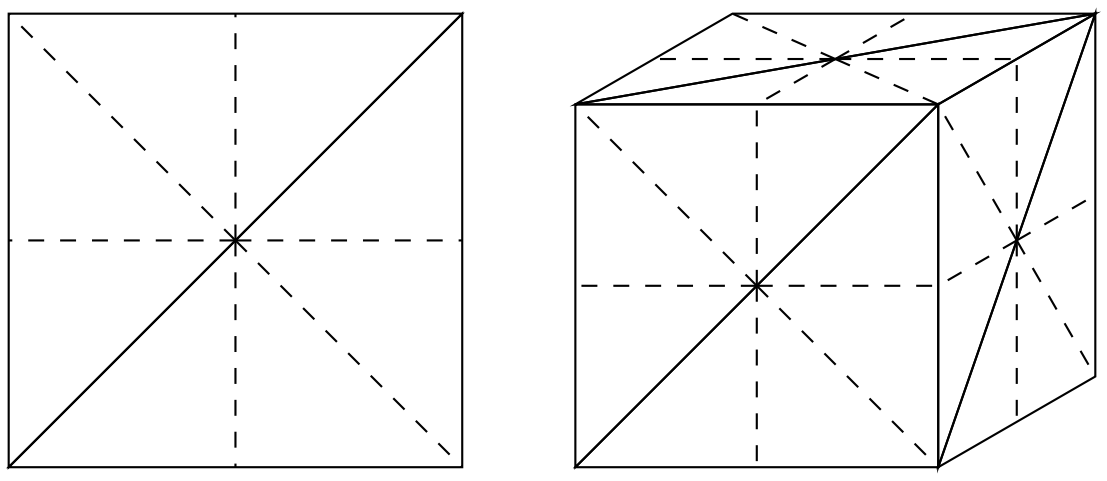

Given a permutation~$\pi \colon \set{1,\dots,d} \to \set{1,\dots,d}$ and canonical unit vectors~$\fre_1,\dots, \fre_d \in \mathbb{R}^d$, we define the Kuhn simplex
\begin{align}
  \label{eq:kuhn-MT}
  T_\pi \coloneqq [0, \fre_{\pi(1)}, \fre_{\pi(1)}+\fre_{\pi(2)}, \dots, \fre_{\pi(1)}+\dots+\fre_{\pi(d)}].
\end{align} 
Following \cite[Sec.~4.1]{Bey00}, we use these~$d!$ Kuhn simplices to obtain a partition of the unit cube $\Omega = (0,1)^d$; that is, we define the so-called Kuhn triangulation
\begin{align}\label{eq:DefKuhnDecomp}
  \tria_0 \coloneqq \lbrace T_\pi\mid \pi \colon \set{1,\dots,d} \to \set{1,\dots,d}\text{ is a permutation}\rbrace.
\end{align} 
To apply the algorithm of Maubach, displayed in Algorithm~\ref{algo:Maubach}, we assign to each simplex $T_\pi \in \tria_0$ the tag $k \coloneqq d$, which we denote by 
\begin{align*}
  T_\pi \coloneqq [0, \fre_{\pi(1)}, \fre_{\pi(1)}+\fre_{\pi(2)}, \dots, \fre_{\pi(1)}+\dots+\fre_{\pi(d)}]_k.
\end{align*}
\begin{figure}
  \begin{algorithm}[H]
    \caption{Bisection of $d$-simplex (version by Maubach~\cite{Maubach95})}
    \label{algo:Maubach}
    \SetAlgoLined%
    \SetKwFunction{FuncBisection}{Bisection}
    \FuncBisection{$T$}{%

      \KwData{Tagged $d$-simplex~$T=[v_0, \dots, v_d]_k$}
      \KwResult{Children~$\lbrace T_1, T_2 \rbrace = \children(T)$}

      $\bse(T) \coloneqq [v_0,v_k]$\tcp*{bisection edge}
      
      $v' \coloneqq  \bsv(\bse(T)) = (v_0+v_k)/2$\tcp*{bisection vertex}
      $k' \coloneqq k - 1$ for $k \in \set{2, \dots, d}$\ and $k'\coloneqq d$ for $k=1$;
      
      $T_1 \coloneqq [v_0, v_1, \dots, v_{k-1}, v', v_{k+1}, \dots,
      v_d]_{k'}
      $\;%
      
      $T_2 \coloneqq [v_1,v_2,\ldots, v_k,v', v_{k+1}, \dots,
      v_d]_{k'}
      $\;%
    }
  \end{algorithm}
\end{figure}%
The routine is designed in such a way, cf.~\cite[Sec.~2.3]{WeissDeFloriani11}, that after $d$ consecutive bisections of all simplices we obtain the Tucker--Whitney triangulation; that is, a simplicial partition of the cube into $2^d$ reflected Kuhn cubes of half the diameter and edges with length $1/2$ in the $\ell^\infty$-norm, see Figure~\ref{fig:TuckerWhitner}.
\subsection{Generalization to arbitrary simplices}
To generalize the partition of the Kuhn simplex $\widehat{T} \coloneqq [0,\fre_1,\fre_1+\fre_2,\dots,\fre_1+\dots + \fre_d]$ in Algorithm~\ref{algo:Maubach} to arbitrary simplices $T_0 = [v_0,\dots,v_d]$, one simply exploits an affine map $F_{T_0}\colon \widehat{T} \to T_0$ defined via the relation 
\begin{align*}
  v_j = F_{T_0} \Big(\sum_{k=1}^j \fre_k\Big)\qquad\text{for all }j=0,\dots,d.
\end{align*}
More precisely, the descendants of $T_0$ are defined by applying the mapping $F_{T_0}$ to the descendants of $\widehat{T}$ obtained by the application of Algorithm~\ref{algo:Maubach}. Since the algorithm only considers the ordering of the vertices and the tag $k\in\lbrace 1, \dots ,d \rbrace$, the mapping $F_{T_0}$ need not be constructed explicitly: We apply Algorithm~\ref{algo:Maubach} directly to $T_0 = [v_0,\dots,v_d]_d$ and its descendants.
\subsection{Generalization to arbitrary triangulations}\label{subsec:GenArbiTria}
Given an initial triangulation $\tria_0$ of some bounded polyhedral domain $\Omega \subset \mathbb{R}^d$, we can apply the bisection routine in Algorithm~\ref{algo:Maubach} to any initial simplex and its descendants. However, applying the routine naively may cause inconsistencies in the refinement of common faces in the sense that the bisection of simplices $T,T'$ sharing a common face $f = T\cap T'$ might lead to non-matching partitions; that is, their bisection edges satisfy $\bse(T),\bse(T')\subset f$ but $\bse(T) \neq \bse(T')$. To avoid such irregular triangulations, Traxler~\cite{Traxler1997} suggests a ``tight''-coloring condition, which is the special case of coloring with $d=N$ introduced in \cite{DieningGehringStorn23} and displayed in the definition below. The definition involves the set of all vertices $\cP_0$ in the initial triangulation $\tria_0$. Moreover, it uses the set of vertices $\cP(T)$ in a simplex $T$. 
For a triangulation $\tria$, we write $\cP(\tria)\coloneqq\bigcup_{T\in\tria}\cP(T)$.
We denote by $\edges(T)$ the edges of a simplex $T$.
\begin{definition}[$N{+}1$-coloring]\label{def:gcoloring}
  We call the pair~$(\tria_0,\frc)$ an $N{+}1$-colored triangulation if $\tria_0$ is a triangulation in~$\mathbb{R}^d$ and $\frc\colon \cP_0 \to \lbrace 0,\dots,N\rbrace$ is a mapping with~$N \geq d$ such that for each simplex $T\in \tria_0$ the colors of its vertices $\cP(T)$ are distinct.
  If $N = d$, we call the pair~$(\tria_0,\frc)$ tightly colored.
\end{definition}
The coloring is used for the following initialization from \cite[Def.~2]{DieningGehringStorn23}.
\begin{definition}[Colored bisection]\label{def:MaubachInit}
  Let $\tria_0$ be an initial triangulation with $N{+}1$-coloring $\frc$. Let $\lbrace v_0,\dots,v_d\rbrace = \cP(T_0)$ denote the vertices of $T_0\in \tria_0$ ordered by increasing color $\frc(v_j) < \frc(v_{j+1})$ for all $j = 0,\dots,d-1$ and set the tagged simplex
  \begin{equation*}
    T_0 \coloneqq \begin{cases}
      [v_d, v_0, v_1,\dots,v_{d-1}]_d&\text{if }\frc(v_d) = N,\\
      [v_0,v_1,\dots,v_{d}]_d & \text{else}.
    \end{cases}
  \end{equation*}
\end{definition}
For a tightly-colored initial triangulation, the affine operators
\begin{align}\label{eq:DefFinv}
  F^{-1}_{T_0}\colon T_0\to\widehat T \qquad\text{and}\qquad F^{-1}_{T_0'}\colon T_0'\to\widehat T
\end{align}
map vertices of the same color to the same reference vertex. By affinity, they therefore agree on the common face $T_0\cap T_0'$ and induce compatible bisection rules.
This remedies the above-mentioned difficulties of non-matching face refinements.
However, not every initial triangulation can be tightly colored. A more general assumption is Stevenson's matching neighbor condition, which is equivalent to the property that uniform refinements ($n\in \mathbb{N}$ consecutive bisections of all simplices) are conforming \cite[Thm.~4.3 and Rem.~4.4]{Stevenson08}. Since this assumption is rather restrictive in $d \geq 3$ dimensions, \cite{DieningGehringStorn23} introduced the $N{+}1$-coloring. Its main idea is to consider each simplex $T_0\in \tria_0$ as the face of an $N$-simplex in $\mathbb{R}^N$. This does not affect the bisection routine, which has formally been proven in \cite[Thm.~10]{DieningGehringStorn23} and follows by the fact that the surface of the Tucker--Whitney partition is a Tucker--Whitney partition of lower dimension, see Figure~\ref{fig:TuckerWhitner}. Notice that uniform refinements are in general not conforming anymore. However, the relation to the Tucker--Whitney partition reveals that full refinements, that is $n = dk$ with $k\in\mathbb{N}_0$ consecutive refinements of $\tria_0$, lead to conforming triangulations $\tria \eqqcolon \mtree_k$, see \cite[Thm.~7]{DieningGehringStorn23}. 
\begin{figure}
  \begin{algorithm}[H]
    \caption{Bisection with conforming closure (recursive)}\label{algo:closure-recursive}
    \SetAlgoLined%
    \SetKwFunction{FuncBisect}{Refine}
    \FuncBisect{$\tria, T$}{\\
      \KwIn{Conforming triangulation $\tria$ and a $d$-simplex~$T\in \tria$}
      Set $e\coloneqq\bse(T)$ and $\omega_\tria(e) \coloneqq \{S\in \tria~|~e\in\edges(S)\}$\;
      \If{there exists a $T'\in\omega_\tria(e)$ with $\bse(T')\neq e$}{\Return \FuncBisect{\FuncBisect{$\tria,T'$},$T$}\tcp*{flag $T'$ for refinement}}
      
      \Else{\Return $\tria\setminus\omega_\tria(e)\cup\bigcup_{T'\in \omega_\tria(e)}\texttt{Bisection}(T')$\tcp*{conforming mesh}}
    }  
  \end{algorithm}
\end{figure}
The local bisection routine is combined with a closure routine defined in Algorithm~\ref{algo:closure-recursive}. Let $\mtree$ denote the set of all simplices that can be obtained by the iterative application of the local bisection routine in Algorithm~\ref{algo:Maubach} to initial simplices $T_0 \in \tria_0$. 
The set of all possible triangulations $\tria$ that can be obtained by the iterative application of Algorithm~\ref{algo:closure-recursive} reads $\BisecT$. 
\subsection{Generation structure}
For our theoretical study, we exploit a generation structure for vertices, edges, and simplices that has been developed in \cite{DieningStornTscherpel23}. From now on we assume that $\tria_0$ is an initial triangulation with $N{+}1$-coloring $\frc$. We assign to each initial vertex $v\in \cP_0$ the generation
\begin{align*}
  \gen(v) \coloneqq -\frc(v).
\end{align*}
We write  $S = \llbracket v_0,\dots,v_m\rrbracket$ to denote an $m$-simplex $S$ with vertices $\lbrace v_0,\dots,v_m\rbrace = \cP(S)$ sorted by descending generation. 
We extend the notion of generation to $S$ by
\begin{align*}
  \gen(S) \coloneqq \max \lbrace \gen(v)\colon v\in \cP(S)\rbrace.
\end{align*}
We furthermore use the notion of levels~$\level(\bigcdot) \in \lbrace -1,0,1,\dots\rbrace$ and types~$\type(\bigcdot) \in \set{1,\dots, N}$, which are defined for vertices and $m$-simplices by
\begin{equation}
  \label{eq:leveltype}
  \gen(\bigcdot) = N (\level(\bigcdot)-1) + \type(\bigcdot).
\end{equation}
With this notion, we can rewrite the bisection routine in Algorithm~\ref{algo:Maubach}, leading to the equivalent~\cite[Thm.~10]{DieningGehringStorn23} Algorithm~\ref{algo:subsimplex}. The routine assigns a generation $\gen$ to each vertex $v\in \cP_\infty \setminus  \cP_0$ with $ \cP_\infty \coloneqq \bigcup_{T\in \mtree} \cP(T)$.
Note that the generation assigned to a bisection vertex is independent of the simplex producing it, and the bisection vertex is younger than all vertices of that simplex, cf.~\cite[Lem.~15]{DieningGehringStorn23} and \cite[Prop.~3.7]{DieningStornTscherpel23}. In particular, the vertices of each simplex have distinct generations.
\begin{figure}
  \begin{algorithm}[H]
    \caption{Bisection of $m$-subsimplex in dimension~$N$}\label{algo:subsimplex}    
    \SetAlgoLined%
    \SetKwFunction{FuncBisection}{Bisection}  
    \KwIn{$m$-simplex $S=\simplex{v_0, \dots, v_m}$ with $1\leq m \leq N$}
    
    \KwOut{Bisection edge $\bse(S)$ and generation of the bisection vertex~$\bsv(S) = \textup{mid}(\bse(S))$}
    \eIf{$\level(v_m) \neq \level(v_{m-1})$}{
      $\bse(S) \coloneqq \simplex{v_{m-1}, v_m}$\tcp*{Two oldest vertices}
      $\gen(\bsv(S)) \coloneqq \gen(v_{m-1}) + N$\;
    }{
      $j \coloneqq \min \set{k\colon \level(v_k) = \level(v_m)}$\;
      $\bse(S)\coloneqq \simplex{v_j,v_m}$\tcp*{Youngest and oldest vertex of old level}
      $\gen(\bsv(S)) \coloneqq \gen(v_m) + 2N+1 - \type(v_j)$\;}
  \end{algorithm}%
\end{figure}%
\section{Embedding-independent distance}\label{sec:EmbeddIndepDist}
In this section we introduce and prove this paper's theoretical foundation: a lemma that bounds the distance between newly created vertices $\bsv(M)$ with $M\in \tria$ and $v\in \cP(\refine(\tria,M))\setminus \cP(\tria)$.  Our main theoretical tool is an intrinsic notion of distance introduced in the following subsection.
\subsection{Notion of distance}
In this subsection, we introduce a notion of distance that is independent of the geometric embedding of the initial mesh into~$\mathbb{R}^d$.
\begin{definition}[Pullback mapping $\Phi$]
Let $\widehat{T}$ denote the Kuhn simplex~$[0,\fre_1,\fre_1+\fre_2,\dots, \fre_1+ \dots+ \fre_N]$ in $\mathbb{R}^N$. For $T_0 \in \tria_0$ let $\Phi_{T_0}$ be the affine mapping from $T_0$ onto a $d$-face of $\widehat{T}$ such that the colors are preserved in the sense that any vertex $v\in \cP(T_0)$ satisfies $\Phi_{T_0}(v) =\sum_{k=1}^j \fre_k$ for some $j \in \lbrace 0 ,\dots, N\rbrace$ and its color equals, cf.~\cite[Eq.~3.10]{DieningStornTscherpel23}, 
\begin{align*}
\frc(v) = \begin{cases}
 N &\text{for }j = 0,\\
 j-1&\text{for }j=1,\dots,N.
\end{cases}
\end{align*}%
Since on a common face $T_0\cap T_0'$ with $T_0'\in \tria_0$ two such maps agree at all vertices and hence everywhere, we can extend these mappings to the global continuous map $\Phi\colon \overline{\Omega} \to \widehat{T}$ with $\Phi|_{T_0} \coloneqq \Phi_{T_0}$ for all $T_0\in \tria_0$.
\end{definition}
The map $\Phi$ sends each initial simplex onto a face of the $N$-dimensional Kuhn simplex. More precisely, we have the following.
\begin{lemma}[Reduction to the $d$-dimensional Kuhn simplex]\label{lem:reference-projection}
Let $T_0\in\tria_0$ with $\Phi(T_0)=[\widehat w_{i_0},\dots,\widehat w_{i_d}]$, where $\widehat w_i\coloneqq\sum_{\ell=1}^i\fre_\ell$ and $0\leq i_0<\dots<i_d\leq N$. The coordinate projection
\begin{align*}
  \pi_{T_0}(x)\coloneqq(x_{i_1},\dots,x_{i_d})
\end{align*}
maps $\Phi(T_0)$ bijectively onto the standard $d$-dimensional Kuhn simplex and commutes with the bisection routine in Algorithm~\ref{algo:Maubach}.
\end{lemma}
\begin{proof}
For $j=0,\dots,d$ we have $\pi_{T_0}(\widehat w_{i_j})=\sum_{\ell=1}^j\fre_\ell$, where $\fre_\ell$ denote the canonical unit vectors in $\mathbb R^d$. Thus, the restriction of $\pi_{T_0}$ to $\Phi(T_0)$ is an affine bijection onto the standard $d$-dimensional Kuhn simplex. Since the affine bijection preserves the ordering of the vertices and maps midpoints to midpoints, it commutes with the bisection routine.
\end{proof}
With this mapping and the $\ell^\infty$-norm we define the following distance.
\begin{definition}[Distance by arbitrary paths]\label{def:metric}
Given a continuous path $\widehat{\gamma}\colon [0,1] \to \widehat{T}$, we define $\Len_\infty(\widehat{\gamma}) \in [0,\infty]$ as the supremum of $\sum_{i=1}^m\|\widehat{\gamma}(t_i)-\widehat{\gamma}(t_{i-1})\|_\infty$ over all partitions $0 = t_0 < \dots < t_m=1$ with $m\in \mathbb{N}$ of the interval $[0,1]$. Furthermore, we define the distance of two points $x,y\in\overline \Omega$ by
\begin{equation}\label{def:path}
 \dist(x,y)\coloneqq \inf_{\substack{\gamma\in C([0,1],\Omegabar)\\ \gamma(0)=x,\ \gamma(1)=y}} \Len_\infty(\Phi\circ\gamma).
\end{equation}
\end{definition}
The following lemma verifies that $\dist \colon \Omegabar \times \Omegabar \to \mathbb{R}_{\geq 0}$ defines a metric.
\begin{lemma}[Intrinsic reference metric]\label{lem:metric}
The function $\dist$ is a metric on $\overline\Omega$. It satisfies $\|\Phi(x)-\Phi(y)\|_\infty\leq\dist(x,y)$ for all $x,y\in\overline\Omega$ with equality if $x,y\in T_0\in\tria_0$.
\end{lemma}
\begin{proof} 
Let $x,y\in \overline \Omega$. The reference length of every path from $x$ to $y$ is at least $\|\Phi(x)-\Phi(y)\|_\infty$. If $x,y$ belong to a common initial simplex, the segment $[x,y]$ attains this bound. It remains to show that the mapping $\dist$ is indeed a metric. The connected finite triangulation admits polygonal paths between any two points, so $\dist$ is finite. Symmetry and the triangle inequality follow by reversing and concatenating paths, respectively. It remains to show positivity. If $x$ and $y$ belong to a common initial simplex, this follows from the equality above and the injectivity of $\Phi$ on that simplex. Otherwise, let $S_x\coloneqq \bigcup\lbrace T_0\in\tria_0\colon x\in T_0\rbrace$ and denote its boundary relative to $\overline{\Omega}$ by $\partial S_x$. Since $\tria_0$ is finite, $S_x$ is a closed neighborhood of $x$, and $y\notin S_x$. Every path from $x$ to $y$ thus meets $\partial S_x$. Each $z\in\partial S_x$ differs from $x$ but belongs to a common initial simplex with $x$, so $\Phi(z)\ne\Phi(x)$. By compactness we obtain
\begin{align*}
 0 &< \min_{z\in\partial S_x}\|\Phi(z)-\Phi(x)\|_\infty \leq \dist(x,y).\qedhere
\end{align*}
\end{proof}
\begin{remark}[Length structure]
  Our distance is a special case of a distance associated to a length structure. This general concept is investigated for example in~\cite{BuragoBuragoIvanov01}.
\end{remark}
\begin{remark}[Polygonal paths]\label{rem:Polygonal paths}
The infimum in the definition of $\dist$ is unchanged if one restricts to polygonal paths whose segments each lie in an initial simplex. 
Indeed, starting at the current point of a continuous path $\gamma$, we choose an initial simplex containing that point and replace the subpath up to its last visit to this simplex by the corresponding segment. We proceed iteratively and terminate after at most $\#\tria_0$ simplices have been visited.
\end{remark}
\begin{lemma}[Length of an edge]\label{lem:pop-sharp-edge}
Every edge $e=[a,b]\in\edges(\mtree)$ satisfies
\begin{align}\label{eq:pop-level-edge}
  \dist(a,b)=\|\Phi(a)-\Phi(b)\|_\infty=2^{-\level(e)}=2^{1-\level(\bsv(e))}.
\end{align}
\end{lemma}
\begin{proof}
Let $e\in\edges(\mtree)$ with $e\subset T_0\in\tria_0$. By \cite[Prop.~3.7]{DieningStornTscherpel23}, successive bisections of the face $\Phi(T_0)$ agree with the induced bisection routine on the $N$-dimensional Kuhn simplex, including the generations assigned to the new vertices. It therefore suffices to investigate the edges in the refinement tree of the $N$-dimensional Kuhn simplex $\widehat T$.
Every edge bisected during the first full refinement cycle joins distinct vertices of $\widehat T$ and hence has length one in the $\ell^\infty$-norm. Since each full refinement yields reflected Kuhn simplices of half the size, an edge bisected during the $k$-th full refinement cycle has length $2^{1-k}$. For $k=\level(\bsv(e))$, Lemma~\ref{lem:metric} therefore yields $\dist(a,b)=2^{1-k}$. Algorithm~\ref{algo:subsimplex} then gives $\level(\bsv(e))=\level(e)+1$.
\end{proof}
\begin{remark}[Alternative reference norms]\label{rem:alternative-reference-norms}
The construction in Definition~\ref{def:metric} works with any norm on $\mathbb R^N$. For example, let $x\in\mathbb R^N$ with absolute values of its coordinates in decreasing order $|x|_{(1)}\geq\dots\geq|x|_{(N)}$  and define the norms
\begin{align*}
  \norm{x}_* &\coloneqq \norm{x}_\infty+\frac{1}{N}\norm{x}_1\qquad \text{and}\qquad
  \norm{x}_\sharp \coloneqq\max_{1\leq r\leq N}\frac{2^{(r-1)/N}}{r}\sum_{j=1}^r |x|_{(j)}.
\end{align*}%
We write $\distance_*$ and $\distance_\sharp$ for the corresponding intrinsic distances. For an edge $e=[a,b]\in\edges(\mtree)$, let $t\coloneqq\type(\bsv(e))$ and $\genSharp(e)\coloneqq\gen(\bsv(e))$. The difference $\Phi(a)-\Phi(b)$ has precisely $N+1-t$ nonzero coordinates, all of absolute value $2^{-\level(e)}$, cf.~\cite[Rem.~3.14]{DieningStornTscherpel23}.
Since $2^{(r-1)/N}$ is increasing and $2^{(r-1)/N}/r$ is decreasing for $r=1,\dots,N$, the maximum defining $\norm{\Phi(a)-\Phi(b)}_\sharp$ is attained at $r=N+1-t$.
Consequently, the analogue of Lemma~\ref{lem:metric} yields
\begin{align*}
  \distance_*(a,b)&=2^{-\level(e)}\Big(1+\frac{N+1-t}{N}\Big),\\
  \distance_\sharp(a,b)&=2^{-\level(e)}2^{(N-t)/N}=2^{1-\genSharp(e)/N}.
\end{align*}
The latter distance measures the sharp generation of an edge exactly on the exponential scale, whereas $\dist$ measures its level. Since both edge lengths are strictly decreasing functions of $\genSharp(e)$ and the bisection edge of a simplex is its $\sharp$-oldest edge, cf.~\cite[Lem.~3.13(b)]{DieningStornTscherpel23}, $\Bisec$ bisects a longest edge with respect to either intrinsic metric.
\end{remark}
\begin{lemma}[Dyadic reference coordinates]\label{lem:dyadic-reference}
Every vertex $v\in\cP_\infty\setminus\cP_0$ satisfies
\begin{align*}
  \Phi(v)\in2^{-\level(v)}\mathbb Z^N.
\end{align*}
\end{lemma}
\begin{proof}
Let the vertex $v\in\cP_\infty\setminus\cP_0$ result from the bisection of the edge $e=[a,b]\in\edges(\mtree)$, so that $v=\bsv(e)$. Algorithm~\ref{algo:subsimplex} and \eqref{eq:leveltype} give $\level(v)=\level(e)+1$, so both endpoints have level at most $\level(v)-1$. Since the images of the initial vertices under $\Phi$ have coordinates in $\lbrace0,1\rbrace$, induction over the level and the identity $\Phi(v)=(\Phi(a)+\Phi(b))/2$ prove the assertion.
\end{proof}

\subsection{Intrinsic and combinatorial distances}\label{subsec:graph-distance}
Our first beneficial insight into our new notion of distance is a connection between our intrinsic distance and the nodal distance of initial vertices discussed in this subsection.
For $x,y\in\cP_0$, let $\delta_\pop(x,y)$ denote the minimal number of initial edges connecting $x$ and $y$; that is, $\delta_\pop(x,x) = 0$ and for $x\neq y$
\begin{align*}
\delta_\pop(x,y) \coloneqq \min\lbrace k\in\mathbb N&\colon\text{there exist }e^1,\dots,e^k\in\edges(\tria_0)\text{ with }x\in e^1,\  y \in e^k,\\
  &\hphantom{\colon}\text{and }e^j\cap e^{j-1}\neq\emptyset\text{ for all }j=2,\dots,k\rbrace.
\end{align*}
 For initial simplices we use the number of steps in a shortest chain with consecutive nonempty intersections; that is, for all $T,K\in \tria_0$
\begin{align*}
\begin{aligned}
  \delta_\tria(T,K)\coloneqq\min\lbrace k\in\mathbb N_0&\colon\text{there exist }T^0,\dots,T^k\in\tria_0\text{ with }T^0=T,\\
  &\hphantom{\colon}T^k=K,\text{ and }T^j\cap T^{j-1}\neq\emptyset\text{ for all }j=1,\dots,k\rbrace.
\end{aligned}
\end{align*}
We further set $\dist(E,F)\coloneqq\inf_{x\in E,y\in F}\dist(x,y)$ for nonempty sets $E,F\subset\overline\Omega$. To relate the combinatorial distances to the intrinsic distance, we use the following property of piecewise affine functions on the initial triangulation.
\begin{lemma}[Lipschitz continuity]\label{lem:InitialGraphLipschitz}
Let $\xi\colon\cP_0\to\mathbb R$ satisfy
\begin{align*}
  \lvert \xi(v)-\xi(w)\rvert\leq 1
  \qquad\text{for every initial edge }[v,w]\in\edges(\tria_0).
\end{align*}
Its continuous piecewise affine interpolant $\xi_h$ on $\tria_0$ satisfies
\begin{align*}
  \lvert \xi_h(x)-\xi_h(y)\rvert\leq d\,\dist(x,y)
  \qquad\text{for all }x,y\in\overline\Omega.
\end{align*}
\end{lemma}
\begin{proof}
Let $T_0\in\tria_0$ be fixed with vertices $w_0,\dots,w_d$ sorted by their images $\Phi(w_j)=\widehat w_{i_j}$, where $\widehat w_i\coloneqq\sum_{\ell=1}^i\fre_\ell$ and $i_0<\dots<i_d$. For any $z\in T_0$ we set the coordinate $u_j(z)\coloneqq(\Phi(z))_{i_j}$ with $j=1,\dots,d$. Since $u_j(w_m)=1$ for $j\leq m$ and $u_j(w_m)=0$ for $j>m$, affine interpolation gives
\begin{align*}
  \xi_h(z)=\xi(w_0)+\sum_{j=1}^d\bigl(\xi(w_j)-\xi(w_{j-1})\bigr)u_j(z).
\end{align*}
Every pair of vertices of $T_0$ is joined by an initial edge, and hence for all $z,z'\in T_0$
\begin{align*}
  \lvert \xi_h(z)-\xi_h(z')\rvert\leq\sum_{j=1}^d\lvert u_j(z)-u_j(z')\rvert\leq d\,\|\Phi(z)-\Phi(z')\|_\infty.
\end{align*}
For general points $x,y\in \overline{\Omega}$, we apply this estimate along polygonal paths whose segments lie in initial simplices, see Remark~\ref{rem:Polygonal paths}.
\end{proof}
\begin{remark}[Sharpness]\label{rem:InitialGraphLipschitzSharpness}
The factor $d$ in Lemma~\ref{lem:InitialGraphLipschitz} is sharp. To see this, we fix an initial simplex $T_0$ with vertices $w_0,\dots,w_d$ ordered as in the proof. Set $\xi(w_j)\coloneqq j\bmod 2$ and extend $\xi$ to the remaining initial vertices by zero. These nodal values differ by at most one along every edge. For $j=1,\dots,d$, label the endpoints of $[w_{j-1},w_j]$ by $a_j,b_j$ such that $\xi(a_j)=0$ and $\xi(b_j)=1$. Set $x\coloneqq d^{-1}\sum_{j=1}^d a_j$ and $y\coloneqq d^{-1}\sum_{j=1}^d b_j$. Since $\xi_h$ is affine on $T_0$, we have $\xi_h(x)=0$ and $\xi_h(y)=1$. Moreover, the vectors $\Phi(b_j)-\Phi(a_j)$ have pairwise disjoint coordinate supports and $\ell^\infty$-norm one. The affinity of $\Phi$ on $T_0$ and Lemma~\ref{lem:metric} therefore yield
\begin{align*}
  \dist(x,y)=\lVert\Phi(y)-\Phi(x)\rVert_\infty=\frac1d\Big\lVert\sum_{j=1}^d\big(\Phi(b_j)-\Phi(a_j)\big)\Big\rVert_\infty=\frac1d.
\end{align*}
Thus, $|\xi_h(y)-\xi_h(x)|=d\,\dist(x,y)$. The case $d=N=3$ is illustrated in Figure~\ref{fig:InitialGraphLipschitzSharpness}.
\end{remark}
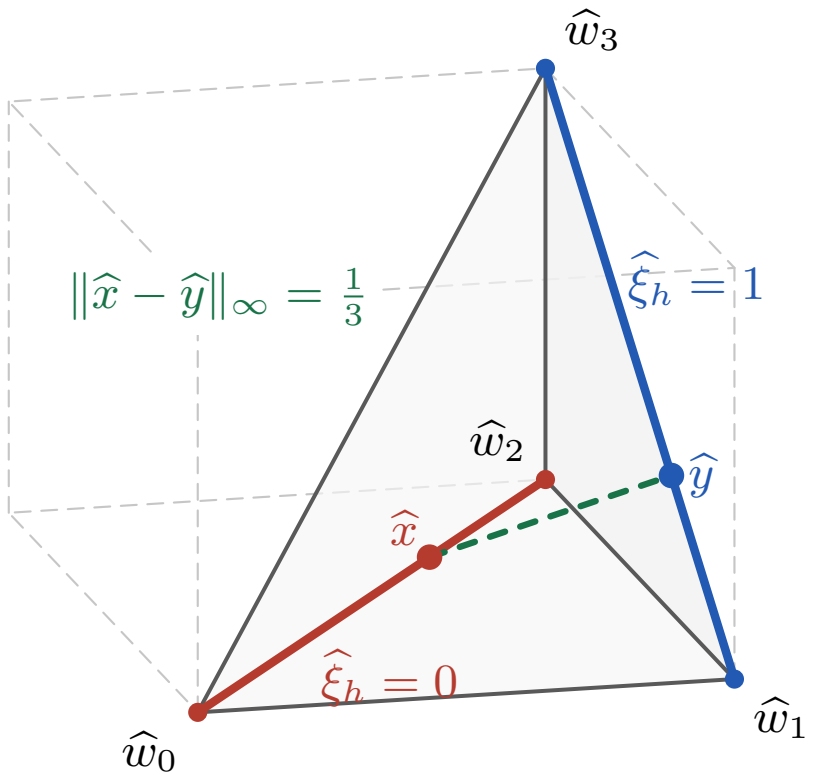
\begin{figure}[ht!]
  \centering
  \begin{tikzpicture}[
    x={(3.55cm,0.22cm)}, y={(-1.25cm,1.32cm)}, z={(0cm,2.72cm)},
    line cap=round, line join=round, font=\small]
    \coordinate (w0) at (0,0,0);
    \coordinate (w1) at (1,0,0);
    \coordinate (w2) at (1,1,0);
    \coordinate (w3) at (1,1,1);
    \coordinate (x) at (2/3,2/3,0);
    \coordinate (y) at (1,1/3,1/3);

    \draw[gray!45, thin, densely dashed]
      (0,0,0)--(1,0,0)--(1,1,0)--(0,1,0)--cycle
      (0,0,1)--(1,0,1)--(1,1,1)--(0,1,1)--cycle
      (0,0,0)--(0,0,1) (1,0,0)--(1,0,1)
      (1,1,0)--(1,1,1) (0,1,0)--(0,1,1);

    \fill[gray!6, fill opacity=.65] (w0)--(w1)--(w3)--cycle;
    \fill[gray!10, fill opacity=.65] (w1)--(w2)--(w3)--cycle;
    \draw[black!65, line width=.75pt] (w0)--(w1)--(w2)--(w3)--cycle;

    \draw[kuhnred, line width=1.6pt] (w0)--(w2);
    \draw[kuhnblue, line width=1.6pt] (w1)--(w3);
    \node[kuhnred, below right, inner sep=2pt]
      at ($(w0)!.32!(w2)$) {$\widehat\xi_h=0$};
    \node[kuhnblue, right, inner sep=3pt]
      at ($(y)!.48!(w3)$) {$\widehat\xi_h=1$};

    \draw[kuhngreen, line width=1.2pt, dashed] (x)--(y);
    \node[kuhngreen, fill=white, inner sep=2pt]
      at (0.25,0.6,0.7) {$\lVert\widehat x-\widehat y\rVert_\infty=\frac13$};

    \foreach \p in {w0,w2} {\fill[kuhnred] (\p) circle[radius=1.8pt];}
    \foreach \p in {w1,w3} {\fill[kuhnblue] (\p) circle[radius=1.8pt];}
    \fill[kuhnred] (x) circle[radius=2.4pt];
    \fill[kuhnblue] (y) circle[radius=2.4pt];
    \node[below left]  at (w0) {$\widehat w_0$};
    \node[below right] at (w1) {$\widehat w_1$};
    \node[above left]  at (w2) {$\widehat w_2$};
    \node[above right] at (w3) {$\widehat w_3$};
    \node[kuhnred, above left, inner sep=2pt] at (x) {$\widehat x$};
    \node[kuhnblue, right, inner sep=3pt] at (y) {$\widehat y$};
  \end{tikzpicture}
  \caption{Sharpness of Lemma~\ref{lem:InitialGraphLipschitz} for $d=N=3$. The reference Kuhn simplex has vertices $\widehat w_j=\Phi(w_j)=\sum_{i=1}^j\fre_i$, and the affine interpolant $\widehat\xi_h$ satisfies $\widehat\xi_h(\widehat w_j)=j\bmod 2$. The points $\widehat x=\Phi(x)=(\widehat w_0+2\widehat w_2)/3$ and $\widehat y=\Phi(y)=(2\widehat w_1+\widehat w_3)/3$ lie on opposite edges. They satisfy $\widehat\xi_h(\widehat y)-\widehat\xi_h(\widehat x)=1$ and $\lVert\widehat x-\widehat y\rVert_\infty=1/3$.}
  \label{fig:InitialGraphLipschitzSharpness}
\end{figure}
\begin{lemma}[Equivalent vertex distances]\label{lem:VertexInitialLayers}
We have for all vertices $x,y\in\cP_0$
\begin{align*}
  \dist(x,y)\leq \delta_\cP(x,y)\leq d\,\dist(x,y).
\end{align*}
\end{lemma}
\begin{proof}
Every initial edge $[a,b]$ satisfies $\|\Phi(a)-\Phi(b)\|_\infty=1$, since its endpoints are mapped to distinct vertices of the Kuhn simplex. Hence its intrinsic length equals one by Lemma~\ref{lem:metric}, so a shortest initial edge path gives the first inequality. The upper bound follows from Lemma~\ref{lem:InitialGraphLipschitz} applied to $\xi(v)\coloneqq\delta_\pop(x,v)$ for $x,v\in \cP_0$.
\end{proof}
\begin{lemma}[Initial layers and intrinsic distance]\label{lem:InitialLayers}
For all initial simplices $T_0,K_0\in\tria_0$ with $T_0 \neq K_0$, we have
\begin{align*}
 \lceil\dist(T_0,K_0)\rceil+1\leq\delta_\tria(T_0,K_0)\leq\lfloor d\,\dist(T_0,K_0)\rfloor+1.
\end{align*}
\end{lemma}
\begin{proof}
Let $T_0,K_0 \in \tria_0$ with $T_0 \neq K_0$. The two graph distances are related by
\begin{align*}
  \delta_\tria(T_0,K_0)-1 = \delta_\pop(\cP(T_0),\cP(K_0)) \coloneqq \min_{v\in \cP(T_0)}\min_{w\in \cP(K_0)} \delta_\pop(v,w)  \eqqcolon m.
\end{align*}
Let $v\in \cP(T_0)$ and $w\in \cP(K_0)$ attain the above minimum, then Lemma~\ref{lem:VertexInitialLayers} yields
\begin{align*}
  \dist(T_0,K_0)\leq\dist(v,w)\leq\delta_\pop(v,w)=m.
\end{align*}
For the reverse inequality, let $\xi(v)\coloneqq\min_{w\in\cP(K_0)}\delta_\cP(v,w)$ and denote its piecewise affine interpolant by $\xi_h$. Then $\xi_h=0$ on $K_0$ and $\xi_h\geq m$ on $T_0$. Lemma~\ref{lem:InitialGraphLipschitz} therefore gives $m\leq d\,\dist(T_0,K_0)$. The proof then follows by the fact that $\delta_\tria(T_0,K_0)$ is integer valued.
\end{proof}

\subsection{Ancestry relations}\label{subsec:ancestry}
In this subsection we extend the ancestry relation of vertices introduced for the 2D case in \cite{DieningKreuzerStevenson2016}. 
\begin{definition}[Parents of vertices]
  If a $d$-simplex $T = \simplex{v_0,\dots, v_d} \in \bbT$ is bisected, the youngest vertex $v_0$ (highest generation) is set as a parent of $\bsv(T)$ and we write 
  \begin{align*}
    v_0 \parentof \bsv(T).
  \end{align*}
We call the bisection vertex $\bsv(T)$ a child of $v_0$.
\end{definition}
Note that if $v_0 \parentof v_1$, then the edge $[v_0,v_1] \in \edges(\mtree)$ connects the vertices. This motivates the following.
\begin{definition}[Chain of descendants]
 We say that vertices $(v_0,\dots, v_J) \subset \cP_\infty$ with edges $e_j=[v_{j-1},v_j] \in \edges(\mtree)$ form a chain of descendants of length $J \in \setN_0$  if 
\begin{align*}
 v_0 \parentof v_1 \parentof \dotsm \parentof v_J.
\end{align*} 
\end{definition}
An immediate consequence of this definition is the following.
\begin{lemma}[Local chain of descendants]\label{lem:Descendants}
 Any vertex $\bsv(T')$ with $T'\in \mtree$ and $T' \subseteq T \in \mtree$ is connected to $\bsv(T)$ via a chain of descendants $(v_0,\dots,v_J)$; that is,
  \begin{align*}
    \bsv(T) = v_0 \parentof v_1 \parentof \dots \parentof v_J = \bsv(T')\qquad\text{for some }J\in \mathbb{N}_0.
  \end{align*}
\end{lemma}
\begin{proof}
  Let $T\in \mtree$ and $T'\in \mtree$ with $T' \subseteq T$. Then $T'$ is created by a sequence of bisections of $T$; that is, there exist simplices $(T_j)_{j=0}^J \subset \mtree$ with 
  \begin{align*}
    T_0 = T,\quad T_J = T',\quad \text{and}\quad T_j \in \children(T_{j-1})\quad \text{for all }j=1,\dots,J.
  \end{align*}
Since $T_j$ is a child of $T_{j-1}$, the bisection vertex $\bsv(T_{j-1})$ is the youngest vertex of $T_j$. Hence, we obtain $\bsv(T_{j-1})\parentof\bsv(T_j)$ for all $j=1,\dots,J$. This proves the assertion with $v_j\coloneqq\bsv(T_j)$ for all $j=0,\dots,J$.
\end{proof}
A further observation is the following.
\begin{lemma}[Chain of descendants]\label{lem:ChainOfDescendants}
  Let $\tria\in \bisec(\tria_0)$ be some given triangulation with marked simplex $M\in \tria$. Any new vertex $v \in \cP\big(\refine(\tria,M)\big) \setminus \cP(\tria)$ is connected to the bisection vertex $\bsv(M)$ by a chain of descendants $(v_0,\dots, v_J)$ with $(v_j)_{j=0}^J \subset \cP\big(\refine(\tria,M)\big) \setminus \cP(\tria)$ in the sense that
  \begin{align*}
    v = v_0 \parentof v_1 \parentof \dots \parentof v_J = \bsv(M).
  \end{align*}
\end{lemma} 
\begin{proof}
  Let $\tria\in \bisec(\tria_0)$ with marked simplex $M\in \tria$. Moreover, let $v \in \cP\big(\refine(\tria,M)\big) \setminus \cP(\tria)$ be a newly created vertex. By the recursive routine in Algorithm~\ref{algo:closure-recursive} we conclude that $v = \bsv(T)$ for some $T \in \mtree$. There exists, see for example \cite[Lem.~16]{DieningGehringStorn23}, a refinement chain $(T_k)_{k=0}^K\subset \mtree$ for some $K\in \mathbb{N}_0$ with 
  \begin{align*}
    T_0 = M, \quad T_K = T,\quad \text{and}\quad \bse(T_{k-1})\in\edges(T_k)\quad \text{for all }k=1,\dots,K.
  \end{align*}
  For each $T_k$, $k=1,\dots,K$, there exists a descendant $T_k'$ with bisection edge $\bse(T_k') = \bse(T_{k-1})$. Here $T_k'$ can be chosen among the descendants actually bisected during the call, since the refinement of $T_{k-1}$ bisects its bisection edge throughout the current edge patch. Consequently, all bisection vertices along the branch from $T_k$ to $T_k'$ are newly created during this call.   Lemma~\ref{lem:Descendants} reveals the existence of a chain of descendants connecting the bisection vertices $\bsv(T_k)$ and $\bsv(T_{k-1})$. Combining these chains concludes the proof. 
\end{proof}
The following lemma bounds the lengths of chains of descendants. The bound involves the quantity $h(v)\coloneqq 2^{-\gen(v)/N}$ for all vertices $v\in \cP_\infty$.
\begin{lemma}[Length of chains]\label{lem:pop-psi-ancestry}
For $v=v_0\parentof v_1\parentof\dots\parentof v_J=w$ we obtain
\begin{align}\label{eq:pop-psi-ancestry}
  \dist(v,w)\leq\frac{h(v)-h(w)}{2^{1/N}-1}.
\end{align}
\end{lemma}
\begin{proof}
Let $e=[p,q]\in\edges(\mtree)$ with $\gen(p)<\gen(q)$. Lemma~\ref{lem:pop-sharp-edge} and $\level(e)=\level(q)=\lceil\gen(q)/N\rceil$ give
\begin{align*}
  \dist(p,q)=2^{-\level(q)}\leq h(q)\leq2^{-1/N}h(p)\leq\frac{h(p)-h(q)}{2^{1/N}-1}.
\end{align*}
The generations increase strictly along a chain of descendants. Summation of this estimate along the chain leads to a telescopic sum and proves the assertion.
\end{proof}

The following lemma bounds the generation distance of an $m$-simplex $S$, e.g.\ an edge in $\edges(\mtree)$ for $m=1$ or an element in $\mtree$ for $m=d$, and its bisection vertex $\bsv(S)$. The bound involves the following quantity defined for all $m$-simplices $S$ in the complex of $\mtree$ with $1\leq m\leq d$ by
\begin{align*}
  \genSharp(S)\coloneqq\gen(\bsv(S)).
\end{align*}
\begin{lemma}[Generation of bisection vertex]\label{lem:pop-request-jump}
Let $S$ be an $m$-simplex in the complex of $\mtree$ with $1\leq m\leq d$ and let $a \in \cP(S)$ denote its  youngest vertex, then
\begin{align*}
1\leq\gen(\bsv(S))-\gen(a) = \genSharp(S) - \gen(S) \leq \max\{1,2(N-m)\}.
\end{align*}
\end{lemma}
\begin{proof}
Let $S=\simplex{v_0,\dots,v_m}$ be an $m$-simplex with youngest vertex $v_0$. The bisection vertex is younger than all vertices of $S$, which yields the lemma's lower bound. If the two oldest vertices have different levels, then $\genSharp(S)=\gen(v_{m-1})+N$ and $ m-1 \leq \gen(v_0)-\gen(v_{m-1})$. This bounds the jump by $\genSharp(S) - \gen(v_0) \leq N-m+1$.
Otherwise, let $v_j,\dots,v_m$ be the vertices attaining the level $\level(v_m)$.
Algorithm~\ref{algo:subsimplex} yields
\begin{align*}
\genSharp(S) = N \level(v_m) +\type(v_m)+ N + 1 -\type(v_j).
\end{align*}
If $j \geq 1$, the $j$ younger vertices have distinct generations exceeding $N\level(v_m)$, which yields $N\level(v_m)+j\leq \gen(v_0)$. Moreover, we have $m-j \leq \type(v_j)-\type(v_m)$ and so the jump is bounded by 
\begin{align*}
\genSharp(S) - \gen(v_0) \leq N+1-j-(\type(v_j)-\type(v_m))\leq N-m+1.
\end{align*}
If $j=0$, the properties $m \leq \type(v_j)-\type(v_m)$ and $m+1 \leq \type(v_j)$ yield
\begin{align*}
\genSharp(S) - \gen(v_0) = 2N+1+\type(v_m)-2\type(v_j)\leq 2N-2m.
\end{align*}
This yields the lemma's upper bound.
\end{proof}
Combining Lemmas~\ref{lem:ChainOfDescendants} and \ref{lem:pop-psi-ancestry} allows us to bound the distance between a marked simplex and any simplex bisected during its refinement.
\begin{corollary}[Maximal closure distance]\label{cor:elemDist}
Let $\tria\in\BisecT$ and $M\in\tria$. Every simplex $T\in\mtree$ bisected during the call $\refine(\tria,M)$ satisfies
\begin{align*}
 \dist(\bsv(T),\bsv(M))\leq  (2^{1/N}-1)^{-1}\big(2^{-\genSharp(T)/N}-2^{-\genSharp(M)/N}\big).
\end{align*}
\end{corollary}
\begin{proof}
Set $v=\bsv(T)$ and $w=\bsv(M)$. If $v=w$, the generations agree and the distance is zero. Otherwise, there exists a chain of descendants from $v$ to $w$ according to Lemma~\ref{lem:ChainOfDescendants}. Applying Lemma~\ref{lem:pop-psi-ancestry} concludes the proof.
\end{proof}
An immediate consequence is the observation that local refinements can only affect elements within the vicinity of the marked element.
\begin{corollary}[Initial layers reached by refinement]\label{cor:InitialLayers}
Let $\tria\in\BisecT$ and let $M\in\tria$ with initial ancestor $M\subset K_0\in\tria_0$. Every new vertex $w\in\cP(\refine(\tria,M))\setminus\cP(\tria)$ and every initial simplex $T_0$ containing $w$ satisfy
\begin{align*}
\delta_\tria(K_0,T_0)\leq\bigg\lceil\frac{d\,2^{-\gen(w)/N}}{2^{1/N}-1}\bigg\rceil\leq\bigg\lceil\frac{d}{2^{2/N}-2^{1/N}}\bigg\rceil.
\end{align*}
\end{corollary}
\begin{proof}
Let $v\coloneqq\bsv(M)\in K_0$. Corollary~\ref{cor:elemDist} gives $\dist(T_0,K_0)\leq\dist(v,w)<(2^{1/N}-1)^{-1} 2^{-\gen(w)/N}$. Lemma~\ref{lem:InitialLayers} and the strict distance bound prove the first inequality, and $\gen(w)\geq1$ gives the second.
\end{proof}
\subsection{Edge closure and its ancestry}
Closure estimates usually concern marked simplices. However, marking edges is another common strategy used for example in \cite{DieningKreuzerStevenson2016}. We thus focus on both.  The corresponding refinement procedure exploits the following property.

\begin{lemma}[Coarsest edge closure and ancestry]\label{lem:EdgeClosureAncestry}
Let $\tria\in\BisecT$, let $e\in\edges(\tria)$, and let $\gamma=\bsv(e)\in\cP_\infty \setminus \cP(\tria)$.
We set $\tria^{(0)}\coloneqq\tria$ and, as long as $\gamma\notin\cP(\tria^{(j)})$, we choose a simplex $S_j\in\tria^{(j)}$ with $e\in\edges(S_j)$ and set
\begin{align*}
\tria^{(j+1)}\coloneqq\refine(\tria^{(j)},S_j).
\end{align*}
This procedure terminates and produces the coarsest refinement of $\tria$ in $\BisecT$ containing the vertex $\gamma$, independently of the chosen simplices $S_j$. Every vertex $q$ inserted during the procedure is connected to $\gamma$ by a chain of descendants
\begin{align*}
  q=q_0\parentof q_1\parentof\dots\parentof q_J=\gamma.
\end{align*}
\end{lemma}
\begin{proof}
Let $\cU,\tria\in\BisecT$ with $\tria \leq \cU$; that is, $\cU$ is a refinement of $\tria$. Suppose that $\cU$ contains $\gamma=\bsv(e)$. Such a refinement exists by taking a sufficiently fine full refinement of the initial mesh. Suppose inductively that $\tria^{(j)}\leq\cU$ and $\gamma\notin\cP(\tria^{(j)})$. The edge $e$ is then still intact. Since $\cU$ is conforming and contains the midpoint of $e\in\edges(S_j)$, we have $S_j\notin\cU$. Thus $\cU$ contains descendants of $S_j$. As $\refine(\tria^{(j)},S_j)$ is the coarsest conforming refinement of $\tria^{(j)}$ in which $S_j$ is bisected (see \cite[Thm.~5.1]{Stevenson08} or \cite[Thm.~7]{DieningGehringStorn23}), we obtain $\tria^{(j+1)}\leq\cU$. Each step strictly increases the number of simplices. Since this number is bounded by $\#\cU$, the procedure terminates. The same argument applies to every such conforming refinement of $\tria$ containing $\gamma$, proving coarseness and independence of the choices of $S_j$.

Let $q$ be a vertex inserted in the refinement of $S_j$. Lemma~\ref{lem:ChainOfDescendants} yields a chain of descendants connecting $q$ to $\bsv(S_j)$. Since $e\in\edges(S_j)$ and $e$ is bisected during the procedure, there exists a descendant $T\subseteq S_j$ with $\bse(T)=e$ and hence $\bsv(T)=\gamma$. Lemma~\ref{lem:Descendants} yields a chain of descendants connecting $\bsv(S_j)$ to $\gamma$. Combining both chains concludes the proof.
\end{proof}
We denote the mesh obtained by the routine in Lemma~\ref{lem:EdgeClosureAncestry} by $\refine(\tria,e)$.

\section{Application: Closure estimate}\label{sec:Closure}\label{sec:population-intrinsic}
In this section we use our intrinsic notion of distance to verify the closure estimate without depending on quasi-uniformity and shape regularity of the initial mesh. 
Throughout this section, let $\tria_0$ be an $(N+1)$-colored triangulation. 
\subsection{Packing in the initial mesh}
Our bounds involve the maximal vertex patch valence on the initial triangulation,
\begin{align*}
  V\coloneqq\max_{v\in\cP_0}\#\lbrace T_0\in\tria_0\colon v\in T_0\rbrace.
\end{align*}
For $i\in\mathbb N_0$, let $H_i$ denote the maximal number of initial simplices reachable from a given initial simplex in at most $i$ vertex-neighbor steps, including the starting simplex. In other words, $H_i$ is the maximal number of elements $H_i = \max_{T_0 \in \tria_0} \# \tria_0^i(T_0)$ with neighborhoods defined by $\tria_0^0(T_0) \coloneqq \lbrace T_0\rbrace$ and
\begin{align*}
\tria_0^j(T_0)\coloneqq \lbrace K_0 \in \tria_0 \colon K_0 \cap K_0' \neq \emptyset \text{ for some } K_0' \in \tria_0^{j-1}(T_0)\rbrace\ \text{ for all }j=1,\dots,i.
\end{align*}
\begin{lemma}[Number of initial neighbors]\label{lem:initial-neighbor-count}
For every $i\in\mathbb N_0$, we have
\begin{align*}
  H_i\leq1+(d+1)(V-1)\sum_{j=0}^{i-1}\bigl(d(V-1)\bigr)^j.
\end{align*}
\end{lemma}
\begin{proof}
Let $T_0\in\tria_0$ denote a fixed initial simplex. The first step of a shortest chain has at most $(d+1)(V-1)$ choices. At a subsequent step, the current simplex shares a vertex $w$ with the preceding simplex. The next simplex cannot contain $w$, since otherwise the current simplex could be skipped. It must therefore share one of the other $d$ vertices with the current simplex, giving at most $d(V-1)$ choices. Induction proves the bound.
\end{proof}
For $R>0$, we bound the number of vertices of one generation $g\in \mathbb{N}$ in a ball of radius $R2^{-g/N}$ by
\begin{align*}
  C_\pop(R)\coloneqq\sup_{\substack{\gamma\in\cP_\infty\setminus\cP_0\\g\in\mathbb N,\ g\leq\gen(\gamma)}}\#\lbrace v\in\cP_\infty\colon\gen(v)=g,\ \dist(v,\gamma)<R2^{-g/N}\rbrace.
\end{align*}
\begin{lemma}[Packing]\label{lem:pop-psi-packing}
For all $R>0$, we have
\begin{align}\label{eq:pop-psi-packing}
  C_\pop(R)\leq\big\lceil2^{2-1/N}R\big\rceil^d H_{\lceil dR2^{-1/N}\rceil}.
\end{align}
\end{lemma}
\begin{proof}
Let $\gamma\in\cP_\infty\setminus\cP_0$ and let $T_0\in\tria_0$. We fix a generation $g\in\mathbb N$ with $g\leq\gen(\gamma)$ and denote by $k\coloneqq\lceil g/N\rceil$ the corresponding level. For any two vertices $v,w\in\cP_\infty\cap T_0$ of generation $g$ with $\dist(v,\gamma)<R2^{-g/N}$ and $\dist(w,\gamma)<R2^{-g/N}$, Lemma~\ref{lem:metric} and the triangle inequality yield
\begin{align}\label{eq:ProofTat}
  \|\Phi(v)-\Phi(w)\|_\infty=\dist(v,w)<R2^{1-g/N}.
\end{align}
By Lemmas~\ref{lem:dyadic-reference} and \ref{lem:reference-projection}, the projected coordinates $y(v)\coloneqq\pi_{T_0}(\Phi(v))$ belong to $2^{-k}\mathbb Z^d$ and uniquely determine $v$. The set of these projected points is therefore finite and, by \eqref{eq:ProofTat}, is contained in an open cube of side length $R2^{1-g/N}$. An open interval of this length contains at most $\lceil R2^{1+k-g/N}\rceil$ points of a lattice of spacing $2^{-k}$. Since $k-g/N\leq1-1/N$, the number of such vertices in a single initial simplex is bounded by
\begin{align*}
  \big\lceil R2^{1+k-g/N}\big\rceil^d\leq\big\lceil2^{2-1/N}R\big\rceil^d.
\end{align*}
It remains to bound the number of initial simplices intersecting the ball. Let $K_0\in\tria_0$ contain $\gamma$. Any initial simplex $T_0$ intersecting the ball satisfies $\dist(T_0,K_0)<R2^{-g/N}$. Lemma~\ref{lem:InitialLayers} yields the bound
\begin{align*}
  \delta_\tria(T_0,K_0)\leq\lceil dR2^{-g/N}\rceil\leq\lceil dR2^{-1/N}\rceil.
\end{align*}
Hence, at most $H_{\lceil dR2^{-1/N}\rceil}$ initial simplices intersect the ball. Summing the local bounds and taking the supremum over $g$ and $\gamma$ concludes the proof.
\end{proof}

\subsection{Closure estimate}
In this subsection, we derive the closure estimate for adaptively generated meshes $\tria_0 \leq \tria_1 \leq \dots$ with $\tria_{\ell+1} = \refine(\tria_{\ell},\mathcal{M}_\ell)$ for all $\ell \in \mathbb{N}_0$ where either edges $\mathcal{M}_\ell \subset \edges(\tria_\ell)$ ($m=1$) or simplices $\mathcal{M}_\ell \subset \tria_\ell$ ($m=d$) have been marked.
We set $\pop_\ell\coloneqq\cP(\tria_\ell)$ and recall $J\coloneqq\max\{1,2(N-m)\}$ from Lemma~\ref{lem:pop-request-jump}. Furthermore, we define the constant
\begin{align*}
  R_J\coloneqq\frac{1}{2^{1/N}-1}+1+\sum_{i=0}^{J-1}2^{-i/N}.
\end{align*}
\begin{theorem}[Closure]\label{thm:pop-psi-closure}
The local mesh refinement routine satisfies with constant
\begin{align*}
 C\coloneqq\frac{2^{(J-1)/N}}{1-2^{-1/N}}\big\lceil2^{2-1/N}R_J\big\rceil^d H_{\lceil dR_J2^{-1/N}\rceil}
\end{align*}
the closure estimate for all $L\in\mathbb N$
\begin{align}  \label{eq:pop-psi-closure}
  \#\pop_L-\#\pop_0 \leq C\sum_{\ell=0}^{L-1}\#\mathcal M_\ell.
\end{align}
The dependence on the initial triangulation enters only through $H_i$, which is bounded in terms of $d$, $i$, and the maximal initial vertex patch valence $V$ by Lemma~\ref{lem:initial-neighbor-count}. Hence, the constant $C$ is bounded in terms of $d$, $N$, $m$, and $V$ only.
\end{theorem}
\begin{proof}
Our proof adapts the established idea in \cite[Thm.~2.4]{BinevDahmenDeVore2004} and \cite[Thm.~6.1]{Stevenson08} to our improved notion of distance and refines certain arguments therein. For brevity, we set $A\coloneqq(2^{1/N}-1)^{-1}$ and $b_J\coloneqq R_J-A$.
Let $L\in\mathbb N$. By processing the marked simplices successively and omitting requests whose bisection vertices have already been inserted, we may without loss of generality assume that $\mathcal M_\ell=\lbrace S_\ell\rbrace$ consists of a single $m$-simplex and that all requested bisection vertices $\bsv(S_\ell)$ with $\ell = 0,\dots,L-1$ are distinct.

\textit{Step 1 (History of a new vertex).} Let $v\in\pop_\ell\setminus\pop_{\ell-1}$ with some $\ell\in\lbrace1,\dots,L\rbrace$. By Lemmas~\ref{lem:ChainOfDescendants} and \ref{lem:EdgeClosureAncestry}, the vertex $v$ is connected to the requested bisection vertex $\bsv(S_{\ell-1})$ via a chain of descendants. If the youngest vertex of $S_{\ell-1}$ is not an initial vertex, it has been inserted during an earlier refinement step. Proceeding inductively yields a sequence of marked simplices $S_{\ell_0},\dots,S_{\ell_n}$ with $0\leq\ell_0<\dots<\ell_n=\ell-1$ such that the refinement of $S_{\ell_j}$ inserts $S_{\ell_{j+1}}$. Denote by $a_j$ the youngest vertex of $S_{\ell_j}$ and by $\gamma_j\coloneqq\bsv(S_{\ell_j})$ its bisection vertex for all $j=0,\dots,n$.
By design, $a_j$ is connected to $\gamma_{j-1}$ via a chain of descendants for all $j=1,\dots,n$. Moreover, we have $a_0\in\cP_0$. The vertex $v$ is connected to $\gamma_n$ via a chain of descendants. Lemma~\ref{lem:pop-request-jump} yields $\gen(\gamma_0)\leq J$, $\gen(v)\leq \gen(\gamma_n)$, and
\begin{align}\label{eq:pop-psi-history-gen}
  \gen(\gamma_j)\leq \gen(\gamma_{j-1})+J\qquad\text{for all }j=1,\dots,n.
\end{align}
Since $[a_j,\gamma_j]\in\edges(\mtree)$, Lemma~\ref{lem:pop-psi-ancestry} and the edge estimate in its proof, together with the properties $h(a_j)\leq2^{J/N}h(\gamma_j)$ and $(A+2^{-1/N})2^{J/N}-A=2^{(J-1)/N}b_J$, yield
\begin{align*}
  \dist(\gamma_{j-1},\gamma_j)
  &\leq\dist(\gamma_{j-1},a_j)+\dist(a_j,\gamma_j) \leq A\big(h(a_j)-h(\gamma_{j-1})\big)+2^{-1/N}h(a_j)\\
  &\leq A\big(h(\gamma_j)-h(\gamma_{j-1})\big)+2^{(J-1)/N}b_Jh(\gamma_j).
\end{align*}
Summation over the history and another application of Lemma~\ref{lem:pop-psi-ancestry} implies
\begin{align}
\begin{aligned}  \label{eq:pop-psi-history}
  \dist(v,\gamma_i)
  &\leq\dist(v,\gamma_n)+\sum_{j=i+1}^n\dist(\gamma_{j-1},\gamma_j) \\
  &\leq A\big(h(v)-h(\gamma_i)\big)+2^{(J-1)/N}b_J\sum_{j=i+1}^nh(\gamma_j)\quad\text{for all }i=0,\dots,n.
\end{aligned}
\end{align}

\textit{Step 2 (Payments).} 
Let $\mathcal G\coloneqq\lbrace\bsv(S_\ell)\colon\ell=0,\dots,L-1\rbrace$ denote the set of bisection vertices of marked simplices.
Each vertex $\gamma\in\mathcal G$ pays to every vertex $v\in\pop_L\setminus\pop_0$ with $\gen(v)\leq\gen(\gamma)$ and $\dist(v,\gamma)<R_Jh(v)$ the amount
\begin{align*}
  \lambda(\gamma,v) \coloneqq 2^{(J-1)/N}h(\gamma)/h(v).
\end{align*}
For the remaining vertices we set $\lambda(\gamma,v)=0$. Grouping the payments according to the generation $g\coloneqq\gen(v)$ and setting $G\coloneqq\gen(\gamma)$, the packing estimate in Lemma~\ref{lem:pop-psi-packing} bounds the total payment of $\gamma$ by
\begin{align*}
  \sum_{v\in\pop_L\setminus\pop_0}\lambda(\gamma,v)
  &\leq2^{(J-1)/N}C_\pop(R_J)\sum_{g=1}^G2^{-(G-g)/N}\leq\frac{2^{(J-1)/N}}{1-2^{-1/N}}C_\pop(R_J)\leq C.
\end{align*}
We now show that every newly created vertex $v\in\pop_L\setminus\pop_0$ receives a payment of at least one. We consider its history $\gamma_0,\dots,\gamma_n$ constructed in Step~1 and abbreviate $g\coloneqq\gen(v)$ and $g_j\coloneqq\gen(\gamma_j)$ for $j=0,\dots,n$. Let $s$ be the smallest index such that $g_j\geq g$ for all $j=s,\dots,n$. By \eqref{eq:pop-psi-history-gen} and $\gen(\gamma_0)\leq J$, we have
\begin{align*}
  g\leq g_s\leq g+J-1.
\end{align*}
If $\dist(v,\gamma_s)<R_Jh(v)$, then $\gamma_s$ pays at least $ \lambda(\gamma_s,v) \geq 2^{(J-1+g-g_s)/N} \geq 1$ to $v$.
Otherwise, let $i\in\lbrace s,\dots,n\rbrace$ be the largest index with $\dist(v,\gamma_i)\geq R_Jh(v)$. Notice that $i<n$, since \eqref{eq:pop-psi-history} with $i=n$ gives $\dist(v,\gamma_n)<Ah(v)<R_Jh(v)$. The same estimate and $R_J=A+b_J$ yield
\begin{align*}
  (A+b_J)h(v)   &\leq A\big(h(v)-h(\gamma_i)\big)+2^{(J-1)/N}b_J\sum_{j=i+1}^nh(\gamma_j).
\end{align*}
Hence, we obtain
\begin{align*}
  1\leq 2^{(J-1)/N}\sum_{j=i+1}^n\frac{h(\gamma_j)}{h(v)}.
\end{align*}
By the choice of $s$ and $i$, all vertices $\gamma_{i+1},\dots,\gamma_n$ satisfy the conditions for paying to $v$. Thus, every newly created vertex receives a total payment of at least one, whereas every requested bisection vertex pays at most $C$. Summing the payments over all newly created vertices thus yields
\begin{align*}
  \#\pop_L-\#\pop_0
  &\leq\sum_{v\in\pop_L\setminus\pop_0}\sum_{\gamma\in\mathcal G}\lambda(\gamma,v)
  =\sum_{\gamma\in\mathcal G}\sum_{v\in\pop_L\setminus\pop_0}\lambda(\gamma,v)\\
  &\leq C\#\mathcal G
  \leq C\sum_{\ell=0}^{L-1}\#\lbrace\bsv(S)\colon S\in\mathcal M_\ell\rbrace.
\end{align*}
This concludes the proof.
\end{proof}

We can use our closure estimate for populations to conclude an estimate for simplices, involving the maximal initial edge patch valence $V_E\coloneqq\max_{e\in\edges(\tria_0)}\#\lbrace T_0\in\tria_0\colon e\subset T_0\rbrace$ constant and 
\begin{align*}
  K_d\coloneqq\begin{cases}
    2 &\text{if }d=2,\\
    2^{d-1}(d-1)!V_E &\text{if }d\geq3,
  \end{cases}
\end{align*}
\begin{corollary}[Closure estimate for simplices]\label{cor:simplex-closure}
Under the assumptions of Theorem~\ref{thm:pop-psi-closure}, we have for all $L\in \mathbb{N}$
\begin{align*}
  \#\tria_L-\#\tria_0 \leq K_d C\sum_{\ell=0}^{L-1}\#\mathcal M_\ell.
\end{align*}
\end{corollary}
\begin{proof}
For $d=2$, Euler's formula and counting the incidences of edges and triangles yield $\#\tria_\ell=2\#\pop_\ell-\#\edges_\partial(\tria_\ell)-2\chi(\overline\Omega)$, where $\edges_\partial(\tria_\ell)$ denotes the set of edges belonging to only one triangle and $\chi(\overline\Omega)$ is the Euler characteristic. Since the number of boundary edges does not decrease under refinement, we obtain $\#\tria_L-\#\tria_0\leq2(\#\pop_L-\#\pop_0)$.

For $d\geq3$, the insertion of a midpoint adds as many simplices as are bisected at that midpoint. Let $q$ be such a midpoint and let $T_0\in\tria_0$ contain $q$. By Lemma~\ref{lem:reference-projection}, we can restrict our analysis to the standard $d$-dimensional Kuhn simplex embedded in the Kuhn cube. Consider the full refinement cycle in which $q$ is created as the midpoint of the diagonal of an $r$-dimensional cube face, $1\leq r\leq d$. All bisections at $q$ occur at the $(d-r+1)$-st step of this cycle, since Algorithm~\ref{algo:Maubach} shortens the active block of old vertices by one at each step. Each simplex bisected at $q$ thus has exactly $2^r$ descendants at the end of the cycle, all containing $q$.
At most $2^d$ small Kuhn cubes contain $q$. In each such cube, $q$ differs from the unique vertex inherited from the coarse cube in exactly $r$ coordinates. Hence precisely $r!(d-r)!$ of its Kuhn simplices contain $q$, by counting the permutations in \eqref{eq:kuhn-MT} that traverse these $r$ coordinate directions first. Using $r!(d-r)!\leq r(d-1)!$ and $r\leq 2^{r-1}$, we can therefore bound the number of simplices bisected at $q$ within $T_0$ by
\begin{align*}
  \frac{2^d r!(d-r)!}{2^r}\leq 2^{d-1}(d-1)!,
\end{align*} Since $q\notin\pop_0$, the minimal initial subsimplex containing $q$ contains an edge. All initial simplices containing $q$ share this subsimplex, so their number is bounded by $V_E$. This yields $\#\tria_L-\#\tria_0\leq K_d(\#\pop_L-\#\pop_0)$.
Multiplying the population bound \eqref{eq:pop-psi-closure} by $K_d$ proves the corollary.
\end{proof}

\section{Conclusion}
We have introduced an intrinsic notion of distance on triangulations that is independent of their geometric embedding and depends only on their combinatorial structure in form of their colors. This allows us to prove a closure estimate for populations and simplices, where the resulting constants can be bounded in terms of the dimension, the number of colors, and the maximal initial vertex patch valence, independently of the sizes and shapes of the initial simplices.
The construction also permits other reference norms, cf.~Remark~\ref{rem:alternative-reference-norms}. For example, a norm adapted to the sharp generation $\genSharp$ distinguishes edges within the same level and can be combined with type-dependent packing estimates and more precise estimates of refinement histories to obtain smaller closure constants. However, these refinements require additional notation and substantially longer proofs. We have therefore chosen the $\ell^\infty$-norm and elementary cube-packing estimates to give a simple presentation of the construction and its application to the closure estimate in a more understandable manner. Optimizing the numerical constants remains a separate question.

\subsection*{Acknowledgments}
ChatGPT has been used to improve the writing. Additionally, it improved our intended version of Lemma~\ref{lem:VertexInitialLayers}. The authors have checked this suggestion and take responsibility for its correctness.

\printbibliography

@article {AksoyluBondHolst03,
    AUTHOR = {Aksoylu, Burak and Bond, Stephen and Holst, Michael},
     TITLE = {An odyssey into local refinement and multilevel
              preconditioning. {III}. {I}mplementation and numerical
              experiments},
   JOURNAL = {SIAM J. Sci. Comput.},
  FJOURNAL = {SIAM Journal on Scientific Computing},
    VOLUME = {25},
      YEAR = {2003},
    NUMBER = {2},
     PAGES = {478--498},
      ISSN = {1064-8275,1095-7197},
   MRCLASS = {65N55 (65N22 65Y20)},
  MRNUMBER = {2058071},
       DOI = {10.1137/S1064827502407676},
       URL = {https://doi.org/10.1137/S1064827502407676},
}

@Article{Bey00,
  author   = {Bey, J.},
  title    = {Simplicial grid refinement: on {F}reudenthal's algorithm and the optimal number of congruence classes},
  journal  = {Numer. Math.},
  year     = {2000},
  volume   = {85},
  number   = {1},
  pages    = {1--29},
  issn     = {0029-599X},
  doi      = {10.1007/s002110050475},
  fjournal = {Numerische Mathematik},
  url      = {https://doi.org/10.1007/s002110050475},
}

@book {BuragoBuragoIvanov01,
    AUTHOR = {Burago, Dmitri and Burago, Yuri and Ivanov, Sergei},
     TITLE = {A course in metric geometry},
    SERIES = {Graduate Studies in Mathematics},
    VOLUME = {33},
 PUBLISHER = {American Mathematical Society, Providence, RI},
      YEAR = {2001},
     PAGES = {xiv+415},
      ISBN = {0-8218-2129-6},
   MRCLASS = {53C23},
  MRNUMBER = {1835418},
MRREVIEWER = {Mario\ Bonk},
       DOI = {10.1090/gsm/033},
       URL = {https://doi.org/10.1090/gsm/033},
}

@unpublished{HolstLichtLyu,
  author = {Holst, Michael and Licht, Martin and Lyu, Zhao},
  title = {Newest Vertex Bisection over General Triangular Meshes},
  note = {Preprint},
  url = {https://martinlicht.github.io/pdf/preprint.nvb.pdf}
}

@article {Mitchell1991,
    AUTHOR = {Mitchell, W. F.},
     TITLE = {Adaptive refinement for arbitrary finite-element spaces with
              hierarchical bases},
   JOURNAL = {J. Comput. Appl. Math.},
  FJOURNAL = {Journal of Computational and Applied Mathematics},
    VOLUME = 36,
      YEAR = 1991,
    NUMBER = 1,
     PAGES = {65--78},
      ISSN = {0377-0427},
   MRCLASS = {65N50 (65N30)},
  MRNUMBER = 1122958,
       DOI = {10.1016/0377-0427(91)90226-A},
       URL = {https://doi.org/10.1016/0377-0427(91)90226-A},
}

@article {Traxler1997,
    AUTHOR = {Traxler, C. T.},
     TITLE = {An algorithm for adaptive mesh refinement in {$n$} dimensions},
   JOURNAL = {Computing},
  FJOURNAL = {Computing. Archives for Scientific Computing},
    VOLUME = {59},
      YEAR = {1997},
    NUMBER = {2},
     PAGES = {115--137},
      ISSN = {0010-485X},
       DOI = {10.1007/BF02684475},
       URL = {https://doi.org/10.1007/BF02684475},
}

@article{DieningGehringStorn23,
 author = {Diening, Lars and Gehring, Lukas and Storn, Johannes},
 title = {Adaptive mesh refinement for arbitrary initial triangulations},
 fjournal = {Foundations of Computational Mathematics},
 journal = {Found. Comput. Math.},
 issn = {1615-3375},
 volume = {26},
 number = {3},
 pages = {1193--1218},
 year = {2026},
 language = {English},
 doi = {10.1007/s10208-025-09698-7},
 zbMATH = {8213683}
}

@article {Stevenson08,
    AUTHOR = {Stevenson, R.},
     TITLE = {The completion of locally refined simplicial partitions
              created by bisection},
   JOURNAL = {Math. Comp.},
  FJOURNAL = {Mathematics of Computation},
    VOLUME = {77},
      YEAR = {2008},
    NUMBER = {261},
     PAGES = {227--241},
      ISSN = {0025-5718},
       DOI = {10.1090/S0025-5718-07-01959-X},
       URL = {https://doi.org/10.1090/S0025-5718-07-01959-X},
}

@article {BinevDahmenDeVore2004,
    AUTHOR = {Binev, Peter and Dahmen, Wolfgang and DeVore, Ron},
     TITLE = {Adaptive finite element methods with convergence rates},
   JOURNAL = {Numer. Math.},
  FJOURNAL = {Numerische Mathematik},
    VOLUME = {97},
      YEAR = {2004},
    NUMBER = {2},
     PAGES = {219--268},
      ISSN = {0029-599X},
   MRCLASS = {65N50 (65N12 65N30 65Y20 68W25 68W40)},
  MRNUMBER = {2050077},
MRREVIEWER = {Thomas Apel},
       DOI = {10.1007/s00211-003-0492-7},
       URL = {https://doi.org/10.1007/s00211-003-0492-7},
}

@article {DieningKreuzerStevenson2016,
    AUTHOR = {Diening, Lars and Kreuzer, Christian and Stevenson, Rob},
     TITLE = {Instance optimality of the adaptive maximum strategy},
   JOURNAL = {Found. Comput. Math.},
  FJOURNAL = {Foundations of Computational Mathematics. The Journal of the
              Society for the Foundations of Computational Mathematics},
    VOLUME = {16},
      YEAR = {2016},
    NUMBER = {1},
     PAGES = {33--68},
      ISSN = {1615-3375,1615-3383},
   MRCLASS = {65N30 (65N12 65N50)},
  MRNUMBER = {3451423},
       DOI = {10.1007/s10208-014-9236-6},
       URL = {https://doi.org/10.1007/s10208-014-9236-6},
}

@article {GaspozHeineSiebert2016,
    AUTHOR = {Gaspoz, Fernando D. and Heine, Claus-Justus and Siebert,
              Kunibert G.},
     TITLE = {Optimal grading of the newest vertex bisection and
              {$H^1$}-stability of the {$L_2$}-projection},
   JOURNAL = {IMA J. Numer. Anal.},
  FJOURNAL = {IMA Journal of Numerical Analysis},
    VOLUME = 36,
      YEAR = 2016,
    NUMBER = 3,
     PAGES = {1217--1241},
      ISSN = {0272-4979,1464-3642},
   MRCLASS = {65N30 (65N12 65N50)},
  MRNUMBER = 3523582,
MRREVIEWER = {Igor\ Bock},
       DOI = {10.1093/imanum/drv044},
       URL = {https://doi.org/10.1093/imanum/drv044},
}

@article {KarkulikPavlicekPraetorius2013,
    AUTHOR = {Karkulik, M. and Pavlicek, D. and Praetorius, D.},
     TITLE = {On 2{D} newest vertex bisection: optimality of mesh-closure
              and {$H^1$}-stability of {$L_2$}-projection},
   JOURNAL = {Constr. Approx.},
  FJOURNAL = {Constructive Approximation. An International Journal for
              Approximations and Expansions},
    VOLUME = {38},
      YEAR = {2013},
    NUMBER = {2},
     PAGES = {213--234},
      ISSN = {0176-4276},
       DOI = {10.1007/s00365-013-9192-4},
       URL = {https://doi.org/10.1007/s00365-013-9192-4},
}

@article{DieningStornTscherpel23,
      title={Grading of Triangulations generated by Bisection}, 
      author={Lars Diening and Johannes Storn and Tabea Tscherpel},
      year={2025},
	  doi = {10.1090/mcom/4102},
	  journal = {Math. Comp.},
}

@article {CarstensenFeischlPagePraetorius2014,
    AUTHOR = {Carstensen, C. and Feischl, M. and Page, M. and Praetorius,
              D.},
     TITLE = {Axioms of adaptivity},
   JOURNAL = {Comput. Math. Appl.},
  FJOURNAL = {Computers \& Mathematics with Applications. An International
              Journal},
    VOLUME = {67},
      YEAR = {2014},
    NUMBER = {6},
     PAGES = {1195--1253},
      ISSN = {0898-1221},
       DOI = {10.1016/j.camwa.2013.12.003},
       URL = {https://doi.org/10.1016/j.camwa.2013.12.003},
}

@Article{WeissDeFloriani11,
  author  = {Weiss, K. and De~Floriani, L.},
  title   = {Simplex and Diamond Hierarchies: Models and Applications},
  journal = {Computer Graphics Forum},
  year    = {2011},
  volume  = {30},
  number  = {8},
  pages   = {2127-2155},
  doi     = {10.1111/j.1467-8659.2011.01853.x},
  url     = {https://onlinelibrary.wiley.com/doi/abs/10.1111/j.1467-8659.2011.01853.x},
}

@article {Maubach95,
    AUTHOR = {Maubach, J. M.},
     TITLE = {Local bisection refinement for {$n$}-simplicial grids
              generated by reflection},
   JOURNAL = {SIAM J. Sci. Comput.},
  FJOURNAL = {SIAM Journal on Scientific Computing},
    VOLUME = {16},
      YEAR = {1995},
    NUMBER = {1},
     PAGES = {210--227},
      ISSN = {1064-8275},
       DOI = {10.1137/0916014},
       URL = {https://doi.org/10.1137/0916014},
}

@article {Kossaczky94,
    AUTHOR = {Kossaczk\'{y}, Igor},
     TITLE = {A recursive approach to local mesh refinement in two and three
              dimensions},
   JOURNAL = {J. Comput. Appl. Math.},
  FJOURNAL = {Journal of Computational and Applied Mathematics},
    VOLUME = {55},
      YEAR = {1994},
    NUMBER = {3},
     PAGES = {275--288},
      ISSN = {0377-0427},
   MRCLASS = {65N50 (65M50)},
  MRNUMBER = {1329875},
       DOI = {10.1016/0377-0427(94)90034-5},
       URL = {https://doi.org/10.1016/0377-0427(94)90034-5},
}

@article {WuChen06,
    AUTHOR = {Wu, Haijun and Chen, Zhiming},
     TITLE = {Uniform convergence of multigrid {V}-cycle on adaptively
              refined finite element meshes for second order elliptic
              problems},
   JOURNAL = {Sci. China Ser. A},
  FJOURNAL = {Science in China. Series A. Mathematics},
    VOLUME = {49},
      YEAR = {2006},
    NUMBER = {10},
     PAGES = {1405--1429},
      ISSN = {1006-9283,1862-2763},
   MRCLASS = {65N55},
  MRNUMBER = {2287269},
MRREVIEWER = {Dietrich\ Braess},
       DOI = {10.1007/s11425-006-2005-5},
       URL = {https://doi.org/10.1007/s11425-006-2005-5},
}

@article {WuZheng17,
    AUTHOR = {Wu, J. and Zheng, H.},
     TITLE = {Uniform convergence of multigrid methods for adaptive meshes},
   JOURNAL = {Appl. Numer. Math.},
  FJOURNAL = {Applied Numerical Mathematics. An IMACS Journal},
    VOLUME = {113},
      YEAR = {2017},
     PAGES = {109--123},
      ISSN = {0168-9274},
   MRCLASS = {65N55 (65N30)},
  MRNUMBER = {3588590},
MRREVIEWER = {Elena Zampieri},
       DOI = {10.1016/j.apnum.2016.11.005},
       URL = {https://doi.org/10.1016/j.apnum.2016.11.005},
}
\end{document}